\DeclareSymbolFont{AMSb}{U}{msb}{m}{n}
\documentclass[a4paper,12pt,noamsfonts]{amsart}
\pdfoutput=1

\title[Dihedral Galois $j$-maps and rank 64]
{Dihedral Galois $j$-maps and geometric Mordell--Weil rank $64$}
\author{Jun-Yong Park}
\date{}
\subjclass[2020]{Primary 14J27, 11G05. Secondary 14H40, 11G10}
\keywords{Galois $j$-maps, Mordell--Weil rank, Jacobian elliptic surfaces, cyclic covers, isogenies}

\usepackage[charter]{mathdesign}
\SetMathAlphabet{\mathcal}{normal}{OMS}{cmsy}{m}{n}

\DeclareFontShape{T1}{mdbch}{m}{up}{<->ssub*cmr/m/n}{}

\usepackage[dvipsnames]{xcolor}
\usepackage{amsmath,graphicx,amsthm,verbatim,mathtools,thmtools,tikz-cd,url}
\usepackage[a4paper,margin=3.16cm,headsep=15pt,headheight=2cm]{geometry}
\usepackage[shortlabels]{enumitem}
\usepackage[all,cmtip]{xy}
\usepackage{booktabs}
\usepackage{microtype}
\ifdefined\mathscr\else\usepackage{mathrsfs}\fi
\usepackage[pdfencoding=auto]{hyperref}
\hypersetup{pdftitle={Dihedral Galois j-maps and geometric Mordell--Weil rank 64},pdfauthor={Jun-Yong Park}}
\usepackage{subfiles}

\newtheorem{main}{Theorem}
\newtheorem{thm}{Theorem}[section]

\newtheorem{lem}[thm]{Lemma}

\newtheorem{prop}[thm]{Proposition}
\theoremstyle{definition}

\newtheorem{rmk}[thm]{Remark}

\numberwithin{equation}{section}

\allowdisplaybreaks[1]
\renewcommand\arraystretch{1.5}

\newcommand{\bZ}{\mathbb{Z}}

\newcommand{\cO}{\mathcal{O}}

\newcommand{\cP}{\mathcal{P}}

\newcommand{\diff}{d}

\DeclareMathOperator{\rk}{rk}

\newcommand{\Me}{\overline{\mathcal{M}}_{1,1}}

\newcommand{\CMe}{\overline{M}_{1,1}}

\newcommand{\I}{{\mathop{\rm I}}}

\newcommand{\Qlb}{\overline{\Qb}_\ell}

\newcommand{\Pb}{\mathbb{P}}

\newcommand{\Cb}{\mathbb{C}}

\newcommand{\Fb}{\mathbb{F}}

\newcommand{\Qb}{\mathbb{Q}}

\newcommand{\et}{{\acute{et}}}

\DeclareMathOperator{\GL}{GL}

\DeclareMathOperator{\Sym}{Sym}

\DeclareMathOperator{\Hom}{Hom}

\DeclareMathOperator{\tr}{Trace}

\renewcommand{\setminus}{\smallsetminus}

\newcommand{\qb}{\overline{\Qb}}

\DeclareMathOperator{\Jac}{Jac}

\DeclareMathOperator{\Ram}{Ram}
\DeclareMathOperator{\diag}{diag}

\begin{document}

\begin{abstract}
We construct two non-isotrivial Jacobian elliptic surfaces over $\mathbb{P}^1_{\mathbb{Q}}$ whose $j$-maps over $\mathbb{C}$ are Galois with dihedral groups. A cyclic base change of degree $13$ takes the first surface to the second and raises the geometric Mordell--Weil rank from $40$ to $64$. An equivariant isogeny between the Jacobians of two genus $12$ cyclic covers accounts for the entire rank gain.
\end{abstract}
\maketitle
\setlength{\abovedisplayskip}{5pt plus 2pt minus 2pt}
\setlength{\belowdisplayskip}{5pt plus 2pt minus 2pt}
\setlength{\belowdisplayshortskip}{4pt plus 2pt minus 2pt}

\section{Introduction}

For semistable Jacobian elliptic surfaces over $\Pb^1_{\Cb}$ with cyclic Galois $j$-maps, the geometric Mordell--Weil rank is at most $56$, a bound attained at Faltings height $210$ by the example studied by Shioda~\cite{Shioda86} and Stiller~\cite[Thm.~4.2]{Stiller_Picard}. We construct a semistable surface with a dihedral Galois $j$-map and geometric rank $64$. It arises from a surface of rank $40$ by a cyclic base change of degree $13$ branched over the two points where the classifying map has ramification multiplicity greater than one.

\medskip

Let $f\colon X\to\Pb^1_{\Cb}$ be a relatively minimal non-isotrivial Jacobian elliptic surface with semistable fibres. Write $\omega_{X/\Pb^1}$ for the relative dualizing sheaf. The fundamental line bundle is $L=(R^1f_*\cO_X)^\vee\simeq f_*\omega_{X/\Pb^1}$, and the Faltings height is $n=\deg L=\chi(\cO_X)$. Write $\Me$ for the moduli stack of stable elliptic curves, identified with the weighted projective stack $\cP(4,6)$. Let $c\colon\Me\to\CMe$ be its coarse moduli map. Let $\varphi_X$ be the classifying map of the associated stable elliptic fibration. If $z$ is an affine coordinate on the base, the \emph{$j$-map} $j_X=c\circ\varphi_X$ is the composite
\[
 \Pb^1_z\xrightarrow{\ \varphi_X\ }\Me\xrightarrow{\ c\ }\CMe\simeq\Pb^1_j,
\]
where the projective lines are over $\Cb$ and $j$ is the affine coordinate on the target. We write $j_X(z)$ for the rational function obtained by pulling back $j$ along $j_X$. We call $j_X$ \emph{Galois} if the induced extension $\Cb(z)/\Cb(j_X(z))$ is Galois.

\begin{main}\label{thm:rank64}
The elliptic curve
\[
 E_0\colon y^2=x^3-3s^{40}x+1+\frac{s^{120}}{676}
\]
has Mordell--Weil rank $40$ over $\Cb(s)$. Its pullback under $s=t^{13}$,
\begin{equation}\label{eq:weier}
 E\colon y^2=x^3-3t^{520}x+1+\frac{t^{1560}}{676},
\end{equation}
has Mordell--Weil rank $64$ over $\Cb(t)$. The two $j$-maps are Galois with dihedral groups of orders $240$ and $3120$, respectively.
The associated Jacobian elliptic surfaces have Faltings heights $20$ and $260$, respectively, and all their singular fibres are of type $\I_1$. 
\end{main}

The fixed-height study of rank jumps in~\cite{ParkRealization}, based on Shepherd--Barron's description of the infinitesimal period map~\cite{SB_Torelli}, led us to explore $\mathcal W_n^{\mathrm{I}_1}\setminus\mathcal W_n^{\mathrm{sb}}$, the locus of surfaces whose singular fibres are all of type $\I_1$ and whose classifying maps have a nonreduced stack-theoretic ramification divisor. Because every fibre is irreducible, the trivial lattice is generated by the fibre and zero section, so the Shioda--Tate formula gives the Mordell--Weil rank as the Picard number minus $2$. In our examples, the two ramification points of high multiplicity are fixed by the rotation subgroup of the Galois group of the $j$-map and provide a natural branch locus for the cyclic base change.

\medskip

For a semistable Jacobian elliptic surface of Faltings height $n>0$ over $\Pb^1_{\Cb}$, the $j$-map has degree $d=12n$, and the ramification indices over $0$ and $1728$ are divisible by $3$ and $2$, respectively~\cite[\S10.1]{SS}. A cyclic quotient of $\Pb^1_{\Cb}$ of degree $d$ is equivalent to $z\mapsto z^d$, so $0$ and $1728$ are the two branch values in the cyclic Galois case.

\medskip

Put their preimages at $0$ and $\infty$, respectively, and rescale $z$. The resulting map is the $j$-map of the model
\[
 y^2=x^3+z^d x+z^d,\qquad j(z)=1728\,\frac{4z^d}{4z^d+27}.
\]
Since $12\mid d$, this model has good reduction at $0$ and $\infty$, and all its singular fibres are of type $\I_1$. Elliptic curves with the same nonconstant $j$-invariant differ at most by a quadratic twist. A ramified quadratic twist at a place of semistable reduction introduces additive reduction~\cite[\S5.4, (16)]{SS}, so the twist relating the two generic fibres is unramified everywhere and is trivial over $\Cb(z)$. Stiller's rank formula therefore gives a sharp upper bound of $56$ in the semistable cyclic case~\cite[Thm.~4.2]{Stiller_Picard}.

\medskip

We now turn to the dihedral case. The additional symmetry comes from an involution of the cyclic quotient. Let $S_0\to\Pb^1_s$ and $S\to\Pb^1_t$ be the relatively minimal Jacobian elliptic surfaces over $\Cb$ with generic fibres $E_0$ and $E$, respectively. Write $\beta\colon\Pb^1_t\to\Pb^1_s$ for the cyclic base change given by $s=t^{13}$.

\medskip

For $(S',z,m)=(S_0,s,120)$ or $(S,t,1560)$, the coarse $j$-map factors as
\[
 z\longmapsto Z=\frac{z^m}{676}\longmapsto u=Z+Z^{-1}\longmapsto j_{S'}(z)=1728\,\frac{2704}{2702-u}.
\]
The first map is the degree-$m$ quotient by rotations, the second is the degree-$2$ quotient by inversion, and the last is a M\"obius transformation. Let $\zeta_m$ be a primitive $m$th root of unity. Inversion lifts to $z\mapsto\gamma_m/z$ with $\gamma_m^m=676^2$, conjugating the rotation $z\mapsto\zeta_m z$ to its inverse. Together they generate a dihedral group of order $2m=\deg j_{S'}$.

\medskip

Since $Z=s^{120}/676=t^{1560}/676$, the quotient by rotations for $S$ factors through $\beta$. The order-$13$ subgroup generated by $t\mapsto\zeta_{13}t$ is precisely the deck group of $\beta$. Its invariant sections are precisely the pullbacks of sections of $S_0$. This cyclic group of order $13$ has a unique non-trivial irreducible rational representation, $\Qb(\zeta_{13})$, on which the chosen generator acts by multiplication by $\zeta_{13}$. Its dimension is $12$, so the rank gain is a multiple of $12$. Theorem~\ref{thm:rank64} shows that exactly two copies of this representation occur in the rationalized Mordell--Weil group $E(\Cb(t))\otimes_{\bZ}\Qb$. Their total contribution of $24$ comes from the equivariant isogeny at order~$13$ proved in Section~\ref{sec:match}.

\subsection{Outline of the paper}
In Section~\ref{sec:rank} we compute the ramification divisors of both classifying maps and recover $E_0$ and $E$ from a single pencil of plane cubics at levels $60$ and $780$. Ulmer's rank formula accounts for a contribution of $40$ at both levels. In Section~\ref{sec:match} an involution splits one of the order-$13$ Jacobians. Frobenius traces suggest the twists, and a finite trace comparison together with Faltings' theorem yields the equivariant isogeny accounting for the rank gain of $24$. In Section~\ref{sec:upper} we use a Hermitian curve in characteristic $3119$ to derive a divisibility condition on Frobenius traces. Explicit coefficient calculations exclude all remaining orders, completing the proof of Theorem~\ref{thm:rank64}.

\section{Geometry of the cyclic base change}\label{sec:rank}

\subsection{Ramification and the rank jump}\label{subsec:ramification}
As in the introduction, take $(S',z,m)=(S_0,s,120)$ or $(S,t,1560)$ and put $Z=z^m/676$. For the model of $S'$ in Theorem~\ref{thm:rank64}, the discriminant is $\Delta(z)=-432((1+Z)^2-2704Z)$. Its two distinct non-zero roots in $Z$ give $2m$ simple zeros in $z$. The fibre at $0$ is smooth. At $\infty$, put $\xi=1/z$ and set $x=z^{m/3}x'$, $y=z^{m/2}y'$. The resulting coefficients $-3\xi^{m/3}$ and $\xi^m+1/676$ give a smooth fibre there. Thus $\deg\Delta_{\min}=2m=12n$, giving Faltings heights $20$ and $260$, respectively. All singular fibres are nodal (type $\I_1$).

Write $\Ram(\varphi_{S'})$ for the stack-theoretic ramification divisor of the classifying map, namely the zero divisor of its differential. By Shepherd--Barron~\cite[Lem.~10.2]{SB_Torelli}, this divisor is cut out by the weighted Wronskian. Writing the Weierstrass equation as $y^2=x^3+a_4x+a_6$, we have $a_4=-3z^{m/3}$ and $a_6=1+Z$, so
\[
 3a_6\,\diff a_4-2a_4\,\diff a_6=3m z^{m/3-1}(Z-1)\,\diff z.
\]
In the local model at infinity, the Wronskian has order $m/3-1$. Writing $[\alpha]$ for the divisor of the point $z=\alpha$ and $[\infty]$ for the point at infinity, we obtain
\[
 \Ram(\varphi_{S'})=\left(\frac m3-1\right)([0]+[\infty])+\sum_{\alpha^m=676}[\alpha].
\]
Since $\varphi_S=\varphi_{S_0}\circ\beta$, we have
\[
 \Ram(\varphi_S)=\beta^*\Ram(\varphi_{S_0})+\Ram(\beta),
\]
where $\beta^*$ denotes pullback of divisors and $\Ram(\beta)$ is the ramification divisor of the base change. At $0$ and $\infty$ the stack-theoretic ramification multiplicity rises from $39$ to $13\cdot39+12=519$. All other ramification points of the classifying maps are simple.

In~\cite[\S3.1]{ParkRealization}, the ramification points of the classifying map organize the local deformations used in the period calculation. For $S_0$, the two ramification points of high multiplicity are the fixed points of the rotation subgroup for $j_{S_0}$, so the cover $s=t^{13}$ concentrates the added ramification at those two points.

\subsection{The plane cubic model}\label{subsec:cubic}
Consider the pencil $f(x_1)=v g(x_2)$, where
\[
 f(x_1)=x_1^3-x_1,\qquad g(x_2)=x_2^3-x_2-5/13.
\]
The choice $5/13$ gives $\operatorname{disc}(g)=4-27(5/13)^2=1/13^2$. As shown in \S\ref{subsec:residual}, the splitting field of $g$ is the cubic subfield of $\Qb(\zeta_{13})$, so the branch points of $w^{13}=g(x)$ are rational over the field used in the residual comparison.
The pencil parameter is $v=s^{60}=t^{780}$. We write $v=z^N$ with $(z,N)=(s,60)$ or $(t,780)$, so $m=2N$. The levels $60$ and $780=60\cdot13$ give $E_0$ and $E$, respectively.

The generic cubic is smooth. An affine singularity requires $f'(x_1)=g'(x_2)=0$, which allows only finitely many $v$, and the points at infinity are smooth for $v\ne0,\infty$. Over $\Cb(v)$ we may choose a pair of roots of $f$ and $g$ as origin. After either base change we use a rational point at infinity. Translation between these origins preserves the rank.

\begin{lem}\label{lem:model}
Put $v=u^3$. Over $\Qb(u)$ the plane cubic
\begin{equation}\label{eq:cubic}
 x_1^3-x_1=u^3\left(x_2^3-x_2-\frac5{13}\right),\qquad O=[u:1:0],
\end{equation}
with origin $O$ is isomorphic to $y^2=x^3-3u^2x+1+u^6/676$. Taking $u=s^{20}$ gives $E_0$, and $u=t^{260}$ gives $E$.
\end{lem}

\begin{proof}
Put $a=5/13$, $p=x_1-ux_2$, $w=x_1+ux_2$ and $Q=u^2-1$. Completing the square in $w$ gives
\[
 W^2=-3p^4+bp^2+dp+Q^2,\qquad W=3pw+Q,
\]
where $b=6(1+u^2)$ and $d=-12au^3$. Put $k=d/(2Q)$ and set
\[
 M=\frac{W-Q-kp}{p^2},\qquad R=(M^2+3)p+kM.
\]
Substituting $W=Q+kp+Mp^2$ and completing the square in $p$ gives $R^2=-2QM^3+bM^2-6QM-3(k^2-b)$. Now $x=(-2QM+b/3)/4$ and $y=-QR/4$ give the asserted equation since $1-27a^2/4=1/676$. The substitutions are birational. From $x,y$ we recover $M,R$, then $p=(R-kM)/(M^2+3)$, $W$ and $w=(W-Q)/(3p)$.

At $O$ the function $w$ has a pole and $p/w$ tends to zero. In these coordinates the cubic gives
\[
 pw\bigl(3+(p/w)^2\bigr)=-2Q+2(1+u^2)p/w-4au^3/w.
\]
Thus $3pw\to-2Q$, $p\to0$ and $W\to-Q$. Hence $M$ has a pole at $O$, so the isomorphism of smooth projective curves takes $O$ to the Weierstrass origin.
\end{proof}

Kuwata studied the low-degree cyclic base changes of the Inose fibration~\cite{Kuwata_K3}. In the notation of Kloosterman~\cite[\S2]{Kloosterman_Kuwata}, the substitution $X=4x/u$, $Y=8y/z^{N/2}$ with $u=z^{N/3}$ gives the level-$N$ fibration $\pi_N$,
\[
 Y^2=X^3-48X+64z^{-N}+\frac{16}{169}z^N.
\]
The elliptic curves defined by $f$ and $g$ have distinct $j$-invariants $1728$ and $1728\cdot676$. Kloosterman's bound \cite[Cor.~2.2]{Kloosterman_Kuwata} therefore gives $r_{60}\ge40$, where $r_N$ denotes the geometric rank at level $N$. We obtain equality for this pair.

\subsection{The rank formula}\label{subsec:formula}
For $h=f,g$ let $C_{e,h}$ be the smooth projective model of $w^e=h(x)$, with deck transformation $\delta\colon w\mapsto\zeta_e w$. For $e>1$ let $A_{e,h}$ be the factor of $\Jac C_{e,h}$ for deck characters of exact order $e$, cut out up to isogeny by their rational idempotent. Put
\[
 K_e=\Qb(\zeta_e),\qquad H_e=\Hom^0_{K_e}(A_{e,f},A_{e,g}).
\]
Here $\zeta_e$ acts by $\delta$, and $H_e$ consists of geometric homomorphisms commuting with $\delta$, tensored with $\Qb$. We may compute these over $\qb$ or $\Cb$, since extending algebraically closed fields preserves Hom. Automorphisms act by pushforward on Jacobians, so Abel--Jacobi pullback identifies their action on cohomology with pullback on the curve.

\begin{prop}\label{prop:formula}
At levels $N=60,780$ the Mordell--Weil rank of the pencil over $\Cb(v^{1/N})$ is
\begin{equation}\label{eq:rank}
 r_N=6+\sum_{\substack{e\mid N\\ e>1}}\dim_{\Qb} H_e.
\end{equation}
In particular $r_{60}=\rk E_0(\Cb(s))$ and $r_{780}=\rk E(\Cb(t))$.
\end{prop}

\begin{proof}
On the product of $w_1^N=f(x_1)$ and $w_2^N=g(x_2)$ the ratio $v^{1/N}=w_1/w_2$ is invariant under the diagonal deck action. The simple zeros ensure connectedness ($e_{N,f}=e_{N,g}=1$ in Ulmer's notation) and verify the multiplicity condition in~\cite[(4.1.1)]{Ulmer_Jacobians}. Their base curves are rational, so the constant trace vanishes. Ulmer's formula \cite[Prop.~5.6, \S6.3 and Thm.~6.4]{Ulmer_Jacobians} gives the rank of the equivariant Hom group between the two Jacobians, corrected by $-c_1(N)+c_2(N)$.

The correction $c_1(N)$ counts excess fibre components away from $0,\infty$. For $\lambda\in\Cb^\times$ a reducible plane cubic $f(x_1)=\lambda g(x_2)$ would contain a line. This line can be neither horizontal nor vertical, and the line at infinity is not a component. Thus $f(Ax_2+B)=\lambda g(x_2)$ for some $A\ne0$. The quadratic terms give $B=0$, contradicting the constant terms. The closure in $\Pb^1\times\Pb^1$ has no boundary component. At the nine pairs of zeros and the pair of poles the pencil is locally given, up to units, by $u_1/u_2$ and $(u_2/u_1)^3$, respectively. One blow-up at each point resolves the pencil and each exceptional curve maps onto the base. Thus $c_1(N)=Nc_1(1)=0$.

By~\cite[\S6.1 and (6.3.1)]{Ulmer_Jacobians}, a pair of zeros or a pair of poles of multiplicities $a,b$ has $\gcd(a,b,N)$ diagonal $\mu_N$-orbits above it. For zeros and poles separately, the correction sums the orbit counts, subtracts the two support sizes and adds one. Since $3\mid N$, this gives
\[
 c_2(N)=(9-3-3+1)+(\gcd(3,N)-1-1+1)=6.
\]
The maps $w\mapsto w^{N/e}$ identify the factors of exact order $e$ at level $N$ with $A_{e,h}$ up to isogeny. Equivariant maps preserve this decomposition, and the invariant part vanishes since the quotient is rational. This proves~\eqref{eq:rank}. Lemma~\ref{lem:model} identifies the two ranks.
\end{proof}

\subsection{The contribution from the common orders}\label{subsec:common}
For $1\le i<e$ prime to $e$, the holomorphic forms of character $\zeta_e^{-i}$ have basis
\[
 x^j\,\diff x/w^i,\qquad 0\le j<\lceil3i/e\rceil-1.
\]
Indeed every differential of this character is a rational function of $x$ times $\diff x/w^i$. Regularity at finite points forces this function to be a polynomial since the roots of $h$ are simple. At infinity $x,w$ have pole orders $e/m,3/m$ for $m=\gcd(e,3)$. Thus the displayed form has order $(3i-e(j+1))/m-1$, which is non-negative precisely when $j+1<3i/e$. Adding the multiplicities for $i$ and $e-i$ gives
$d_e=\dim_{K_e}H^1(A_{e,h},\Qb)=2$ except for $d_3=1$.

Call $i$ \emph{mixed} if $\gcd(i,e)=1$ and $e/3<i<2e/3$. Both Hodge summands then have dimension one. Among the divisors $e>1$ of $780$, only $3,4,6,10$ have no mixed index. Indeed $5$ is mixed for $13$, and Section~\ref{sec:upper} lists a mixed index for each remaining order.

For the four orders without a mixed index, each primitive eigenspace has a single Hodge type, the same for $f$ and $g$. Every $K_e$-linear map on rational homology is therefore a Hodge map. By full faithfulness of the rational Hodge realization of complex abelian varieties up to isogeny, $\dim_\Qb H_e=\varphi(e)d_e^2$, where $\varphi$ is Euler's totient function. Hence
\begin{equation}\label{eq:forty}
 6+\sum_{e\in\{3,4,6,10\}}\dim_\Qb H_e=6+2+8+8+16=40.
\end{equation}

\begin{lem}\label{lem:match}
If $e$ has a mixed index and $H_e\ne0$, then $A_{e,f}$ and $A_{e,g}$ are equivariantly isogenous and $\dim_\Qb H_e=2\varphi(e)$.
\end{lem}
\begin{proof}
A non-zero map in $H_e$ has rank one or two over $K_e$ on rational homology. Rank two gives an isogeny after clearing denominators. In rank one, deck-invariant polarizations split off the kernel and image as $K_e$-stable Hodge substructures. The map identifies a complement of the kernel with the image. Since the total Hodge multiplicities agree at every embedding, the kernel and a complement of the image have the same Hodge type at every embedding. Any $K_e$-linear isomorphism between these lines completes the original map to a Hodge isomorphism, giving the required isogeny.

It remains to compute the equivariant endomorphism algebra of $A_{e,f}$. Put $\eta=\zeta_{2e}$ with $\eta^2=\zeta_e$. Since $f$ is odd, $\tau(x,w)=(-x,\eta w)$ acts on $C_{e,f}$ and $\tau^2=\delta$. At a mixed index $i$ the two Hodge lines of character $\zeta_e^i$ are generated by $\diff x/w^{e-i}$ and the conjugate of $\diff x/w^i$. Their $\tau$-eigenvalues are $\eta^i$ and $-\eta^i$, respectively.

Every equivariant Hodge endomorphism preserves these two lines. After scalar extension at this embedding the endomorphism algebra therefore embeds into the diagonal $2\times2$ matrices, so its dimension over $K_e$ is at most two. The distinct eigenvalues make $1,\tau$ independent. Composition with the isogeny identifies this algebra with $H_e$ as a $K_e$-vector space.
\end{proof}

\medskip

\section{The equivariant isogeny at order \texorpdfstring{$13$}{13}}\label{sec:match}

At a prime order $\ell\nmid60$ with a mixed index, an equivariant isogeny contributes $2(\ell-1)$ by Lemma~\ref{lem:match}. A single such contribution raises $40$ above $56$ only if $\ell>9$. For an irreducible cubic to split over $\Qb(\zeta_\ell)$, as in the branch-point argument of \S\ref{subsec:residual}, we also need $3\mid\ell-1$. The first prime meeting both conditions is $13$, at which the isogeny would contribute $24$. We first split one Jacobian using an involution.

\medskip

Put $\zeta=\zeta_{13}$ and $K=\Qb(\zeta)$. On $w^{13}=a f(x)$, with $a\in\Qb^\times$, the involution $\iota(x,w)=(-x,-w)$ commutes with $\delta$. Denote the images of $1\pm\iota$ on the Jacobian by $A_a^\pm$.

The sign decomposition suggests comparing $A_{13,g}$ with $A_a^+\times A_b^-$. At a split rational prime $q$, choose a generator $r$ of $\Fb_q^\times$ and the prime of $K$ where $\zeta$ reduces to $r^{(q-1)/13}$. Write $\ell=\log_r\bmod13$ and $\chi(x)=\zeta^{\ell(x)}$ for $x\ne0$. Let $C_h(i)$ count the $x\in\Fb_q$ with $h(x)\ne0$ and $\ell(h(x))=i$. Write $T_h$ for the arithmetic Frobenius trace on the $\zeta$-eigenspace of the Jacobian's covariant rational Tate module for $w^{13}=h(x)$. For $k(X)=X^7(X-1)$, \S\ref{subsec:sign-traces} gives the candidate trace $\chi(a)T_k+\chi(b)(T_f-T_k)$. Multiplication by $\chi(a)$ shifts $C(i)$ to $C(i-\ell(a))$, so we test all $13^2$ shift pairs against $C_g$.

At $q=53$ and $79$ the unique matching pairs are $(11,0)$ and $(8,3)$, respectively. A twist $2^u13^v$ gives shift $-u\ell(2)-v\ell(13)$. The rows $(\ell(2),\ell(13))=(1,11)$ and $(4,8)$ are independent modulo $13$, so these two primes recover $a=13^{-1}$ and $b=2^{-2}13^{-1}$ modulo thirteenth powers among these twists. The unique matches at $q=131$ and $157$ are $(5,7)$ and $(0,9)$, in agreement with these twists.

\begin{prop}\label{prop:match}
Let $K=\Qb(\zeta_{13})$. The Jacobian $A_{13,g}$ of the genus-$12$ cyclic cover $w^{13}=x^3-x-5/13$ admits an isogeny over $K$
\[
 \Phi\colon A_{13,g}\longrightarrow D\coloneqq A^+_{1/13}\times A^-_{1/52}
\]
commuting with the order-$13$ deck transformations. Here $A_a^\pm$ are the six-dimensional invariant and anti-invariant factors of the Jacobian of $w^{13}=a(x^3-x)$ under the involution $(x,w)\mapsto(-x,-w)$. In particular, $\dim_{\Qb}H_{13}=24$.
\end{prop}

The two Hodge lines of character $\zeta^{-5}$ are spanned by $\diff x/w^5$ and the conjugate of $\diff x/w^8$. The involution acts on them with opposite signs. Thus each sign factor has rational homology of dimension one over $K$, so each is an abelian variety of dimension six. Over $\qb$ we can rescale $w$ on each cover, so $D$ is equivariantly isogenous to $A_{13,f}$. The dimension assertion then follows from Lemma~\ref{lem:match}.

\medskip

We compare the $13$-adic Tate modules of $A_{13,g}$ and $D$ over $K$. The representation on the second splits into two characters. The next lemma shows why finitely many Frobenius comparisons suffice. Once the determinants agree, the first discrepancy between the traces would give a non-zero quadratic form over $\Fb_{13}$.

\subsection{A finite comparison criterion}

\begin{lem}\label{lem:compare}
Let $\cO$ be a complete discrete valuation ring of characteristic zero with uniformizer $\pi$ and residue field $\Fb_p$, $p$ odd. Let $G$ be a profinite group with finite maximal elementary abelian $p$-quotient $W$. Suppose $\rho,\rho'\colon G\to\GL_2(\cO)$ are continuous representations, both trivial modulo $\pi$, and $\rho'$ is diagonal. Write $\bar g$ for the image of $g$ in $W$. If the characteristic polynomials agree on a subset $S\subset G$ for which the tensors $\bar g\otimes\bar g$, $g\in S$, span $\Sym^2 W$, then they agree on $G$.
\end{lem}

\begin{proof}
The images of $S$ span $W$, since the square of any linear form vanishing on them is zero. If the ratio $\theta$ of the determinants is non-trivial, put $n=\min_g v_\pi(\theta(g)-1)$. Then $(\theta-1)/\pi^n\bmod\pi$ is a non-zero linear form on $W$ vanishing on $S$, a contradiction. Divide both representations by the unique square root of their common determinant in $1+\pi\cO$. Both now have determinant one.

Separate the scalar and traceless parts by writing
\[
 u_g=\tfrac12\tr\rho(g),\qquad X_g=\rho(g)-u_g I.
\]
Put $b(g,h)=\tfrac12\tr(X_gX_h)=u_{gh}-u_gu_h$ and use primes for $\rho'$. Suppose $m=\min_g v_\pi(u_g-u'_g)$ is finite. Since $2-2u_g=\det(\rho(g)-I)\in\pi^2\cO$ and likewise for $u'_g$, we have $m\ge2$. Both $b,b'$ take values in $\pi^2\cO$, and $b-b'$ takes values in $\pi^m\cO$. We show that
\[
 B(g,h)=\pi^{-m}\bigl(b(g,h)-b'(g,h)\bigr)\bmod\pi
\]
descends to a bilinear form on $W$.

To prove additivity, we must control the triple trace in
\[
 b(gh,k)=u_g b(h,k)+u_h b(g,k)+\tfrac12\tr(X_gX_hX_k).
\]
For traceless $2\times2$ matrices,
\[
 \det\left(\tfrac12\tr(X_iX_j)\right)_{i,j=1}^3
 =-\left(\tfrac12\tr(X_1X_2X_3)\right)^2.
\]
Indeed $XY+YX=\tr(XY)I$ makes the triple trace alternating. Both sides thus scale by the square of the change of basis determinant and equal $-1/4$ on $\diag(1,-1),E_{12},E_{21}$.

On any triple the Gram matrix for $b'$ has rank at most one, since the $X'_g$ are diagonal and traceless. Expanding the determinant for $b=b'+(b-b')$ in columns, every surviving term uses at least two columns from $b-b'$. Its valuation is at least $\min(2m+2,3m)=2m+2$. Thus $\tr(X_gX_hX_k)\in\pi^{m+1}\cO$, and the primed triple trace vanishes.

Subtracting the primed identity for $b(gh,k)$, dividing by $\pi^m$ and reducing modulo $\pi$ gives $B(gh,k)=B(g,k)+B(h,k)$, since $u_g\equiv1$ and $b'\equiv0$ modulo $\pi$. Symmetry gives the claimed bilinearity.

By Cayley--Hamilton, $X_g^2=(u_g^2-1)I$. Hence $B(g,g)$ is the reduction of $(u_g-u'_g)(u_g+u'_g)/\pi^m$. It vanishes on $S$, so the spanning hypothesis gives $B=0$. Since $u_g+u'_g\equiv2\bmod\pi$, this contradicts the choice of $m$.
\end{proof}

\subsection{Branch points and residual triviality}\label{subsec:residual}

Let $\Sigma$ consist of the primes of $K$ above $2$ and $13$. The choice of the constant term of $g$ gives
\[
 \operatorname{disc}(f)=4,\qquad
 \operatorname{disc}(g)=4-27(5/13)^2=1/13^2.
\]
The three covers defining $A_{13,g}$ and $D$ have good reduction outside $\Sigma$, where the branch points remain disjoint, the twists are units and $13$ is invertible. The cover for $g$ also has good reduction at $2$.

\medskip

All roots of $g$ lie in $K$. Indeed $13x^3-13x-5$ is irreducible since its reciprocal is Eisenstein at $13$. The discriminant is a square, so the splitting field is cyclic of degree three. It is unramified away from $13$ since $g$ is monic with unit discriminant there. By Kronecker--Weber it lies in $\Qb(\zeta_{13^a})$ for some $a\ge1$. The degree of this field over $K$ is a power of $13$, proving the assertion.

\medskip

Put $\cO=\bZ_{13}[\zeta]$, $\pi=1-\zeta$ and $K_\pi=\operatorname{Frac}(\cO)$. Each cover has genus $12$ by Riemann--Hurwitz, with four totally ramified points. For its Jacobian $J$, the covariant Tate module $T_{13}J$ has rank $24$ over $\bZ_{13}$ and no deck invariants since the quotient is rational. With $\zeta$ acting by $\delta$, the module $T_{13}J$ is torsion-free and hence free of rank two over $\cO$. The two sign factors of $D$ give a direct sum of two free modules of rank one.

\medskip

To check triviality modulo $\pi$, write $R_1,R_2,R_3,R_\infty$ for the four ramification points. All are $K$-rational. The classes of $R_i-R_\infty$ are killed by $\pi$ and sum to zero by the divisor of $w$. This is their only relation up to scalar over $\Fb_{13}$. A function with divisor supported on these points is a deck eigenfunction since its divisor is invariant. It therefore has the form $w^j h(x)$, so its three orders at the $R_i$ are congruent modulo $13$. The classes thus span the two-dimensional space $J[\pi]\simeq T_{13}J/\pi T_{13}J$ over $\Fb_{13}$. The integral projectors $(1\pm\iota)/2$ give the assertion for the sign factors.

\subsection{Frobenius traces on the sign factors}\label{subsec:sign-traces}

At a prime of $K$ outside $\Sigma$ with residue field $\Fb_q$, let $\chi(0)=0$ and let $\chi(a)\in\mu_{13}$ reduce to $a^{(q-1)/13}$ for $a\ne0$.

Suppose the cover $w^{13}=h(x)$ for $h\in\Fb_q[x]$ is totally ramified over each zero of $h$ and over infinity. Then
\begin{equation}\label{eq:trace}
 T_h=-\sum_{x\in\Fb_q}\chi(h(x)).
\end{equation}
Over $x$ with $h(x)\ne0$, the $q$th power map followed by $\delta^k$ fixes all $13$ points if $\zeta^k\chi(h(x))=1$ and none otherwise. Thus the number of fixed points in this fibre is $\sum_{a=0}^{12}(\zeta^k\chi(h(x)))^a$. The ramification points contribute independently of $k$. Writing $T_{h,a}$ for the trace on the $\zeta^a$-eigenspace, the fixed point formula gives $q+1-\sum_{a=1}^{12}\zeta^{ka}T_{h,a}$ fixed points in all. Comparing the coefficients of $k\mapsto\zeta^k$ gives~\eqref{eq:trace}.

\medskip

In dimension two write $\Delta_h$ for the determinant and $T_h^\vee$ for the trace at the inverse character. The polarization pairs these eigenspaces, also on the sign factors of $D$. Thus eigenvalues $a,b$ on one side give $q/a,q/b$ on the other, so
\begin{equation}\label{eq:dual}
 T_h^\vee\Delta_h=qT_h.
\end{equation}

On $w^{13}=a f(x)$ the quotient by $\iota$ has coordinates $X=x^2$, $Z=xw$ and equation
\[
 Z^{13}=a\,k(X),\qquad k(X)=X^7(X-1).
\]
Indeed adjoining $x$ recovers $w=Z/x$, and $\delta$ sends $Z$ to $\zeta Z$. The exponents $7,1,8$ are prime to $13$, so the quotient cover is totally ramified at $0,1,\infty$. Pullback identifies its rational Tate module with the plus part. Thus the traces on $A_a^+,A_a^-$ are $T_{ak},T_{af}-T_{ak}$, respectively.

\subsection{Unramifiedness at \texorpdfstring{$2$}{2}}
We show that both characters of $D$ are unramified at $2$. Write $J(A,B)=\sum_x A(x)B(1-x)$, extending non-trivial characters by zero. Let $\nu$ be the quadratic character and put $A=\chi^7$, $B=\chi$. Since $\chi(x)=A(x^2)$ and $X=x^2$ has $1+\nu(X)$ preimages,
\[
 \sum_x\chi(f(x))=J(A,B)+J(A\nu,B).
\]
Here $\chi(-1)=1$, and the first summand gives the sum for the plus part. We use
\[
 J(A\nu,B)J(A,\nu)=J(A,B)J(AB,\nu),\qquad
 J(A,\nu)=A(4)J(A,A).
\]
The first identity groups the three characters in a Jacobi sum in two ways. The second follows from $\sum_y A(1-y^2)$ by putting $y=1-2z$. In the minus part, $J(AB,\nu)/J(A,\nu)$ contributes a factor $B(4)$, changing $\chi(1/52)$ into $\chi(1/13)$. Indeed, applying the second identity to both sums gives the factor $(AB)(4)/A(4)=\chi(4)$, which cancels $\chi(4)^{-1}$ in $\chi(1/52)=\chi(4)^{-1}\chi(1/13)$. The two Frobenius eigenvalues on the $\zeta$-eigenspace of $D$ are therefore
\[
 -\chi(1/13)J(A,B),\qquad
 -\chi(1/13)J(A,B)\frac{J(AB,AB)}{J(A,A)}.
\]
To pass from these Frobenius values outside $\Sigma$ to inertia above $2$, we use the good reduction of the Fermat curve at $2$.

For $1\le a,b\le12$ with $a+b\not\equiv0\pmod{13}$, let $\psi_{a,b}$ be the Galois character on the $\zeta$-eigenspace of the covariant rational Tate module for $w^{13}=x^a(1-x)^b$. The eigenspace has dimension one since there are three totally ramified points and the quotient is rational. 

The Fermat curve $u^{13}+v^{13}=1$ dominates this cover via $x=u^{13}$, $w=u^av^b$. Since the Fermat curve has good reduction away from $13$, the induced surjection on rational Tate modules shows that $\psi_{a,b}$ is unramified away from $13$. At each prime outside $\Sigma$, formula~\eqref{eq:trace} gives the arithmetic Frobenius value $-J(\chi^a,\chi^b)$.

For $a\in K^\times$, choose $\alpha\in\qb$ with $\alpha^{13}=a$. We use the convention $\kappa_a(\sigma)=\sigma(\alpha)/\alpha$ for the Kummer character $\kappa_a\colon\operatorname{Gal}(\qb/K)\to\mu_{13}$.

Let $\kappa_{1/13}$ be the Kummer character of $1/13$, unramified away from $13$ and with arithmetic Frobenius value $\chi(1/13)$ at each prime outside $\Sigma$. Since $A=\chi^7$, $B=\chi$ and $AB=\chi^8$, the two eigenvalues above are the Frobenius values of
\[
 \kappa_{1/13}\,\psi_{7,1},\qquad
 \kappa_{1/13}\,\psi_{7,1}\,\psi_{8,8}\,\psi_{7,7}^{-1},
\]
respectively. By Chebotarev these are the characters on the $\zeta$-eigenspaces of the plus and minus factors of $D$. Both are unramified at the primes above $2$.

\subsection{The Frobenius spanning condition}
Both representations now factor through the Galois group $G$ of the maximal extension of $K$ unramified away from $13$. Let $W$ be its maximal elementary abelian $13$-quotient. To apply Lemma~\ref{lem:compare}, we need coordinates for the images of arithmetic Frobenius in $W$.

By Kummer's criterion \cite[Thm.~5.34]{Washington}, $13$ does not divide the class number of $K$, since the numerators of $B_2,B_4,\ldots,B_{10}$ are $1,-1,1,-1,5$. Kummer theory therefore pairs $W$ perfectly with the $13$-units $\cO_K[1/13]^\times$ modulo thirteenth powers, with values in $\mu_{13}$. Indeed the valuations outside $13$ of a Kummer representative are divisible by $13$. The absence of $13$-torsion in the class group lets us remove them by a thirteenth power. The unit theorem gives $\dim W=5+1+1=7$, with one dimension each from the prime above $13$ and the roots of unity.

We identify $\mu_{13}$ with $\Fb_{13}$ by taking exponents to base $\zeta$. Write $[u]$ for the class of a $13$-unit $u$, in additive notation, and set $u_d=-\sum_{j\in\Fb_{13}^\times}j^{-d}[1-\zeta^j]$ for $d\in I=\{0,1,2,4,6,8,10\}$.
The Kummer pairing identifies $[u]$ with the linear form on $W$ given by $\kappa_u(\sigma)=\zeta^{[u](\bar\sigma)}$, where $\bar\sigma$ is the image of $\sigma$ in $W$. Thus the $u_d$ lie in the dual space $W^\vee$.
On unit classes the automorphism $\zeta\mapsto\zeta^a$ acts on $u_d$ by $a^d$. These characters are distinct, so the $u_d$ form a basis once we check that none vanishes.

Each of $q=53,79,131,157$ splits completely in $K$. For the generator $r$ of $\Fb_q^\times$ in the table put $z=r^{(q-1)/13}$, $b_j=\log_r(1-z^j)\pmod{13}$ and $v_d=-\sum_{j=1}^{12}j^{-d}b_j$.

Let $F\in W$ be the image of arithmetic Frobenius at the prime where $\zeta$ reduces to $z$. Then $b_j=[1-\zeta^j](F)$, so $v_d=u_d(F)$ by linearity.
Only six logarithms are needed since $b_{13-j}=b_j-j(q-1)/13$. At the prime where $\zeta$ reduces to $z$, arithmetic Frobenius has coordinates $v_d$ because $u^{(q-1)/13}=z^{\log_r u}$ for every residue unit $u$. At the prime where $\zeta$ reduces to $z^a$, reindexing by $j\mapsto aj$ contributes $a^d$, while taking exponents to base $z^a$ divides by $a$. Thus the coordinates are $a^{d-1}v_d$.
\[
\renewcommand{\arraystretch}{0.90}
\setlength{\arraycolsep}{4pt}
\begin{array}{c|rr|c|rrrrrrr}
 q&r&z&(b_1,\ldots,b_6)&v_0&v_1&v_2&v_4&v_6&v_8&v_{10}\\ \hline
53&2&16&(12,9,2,12,0,6)&2&2&3&7&10&4&10\\
79&3&18&(8,1,11,3,12,6)&5&3&5&7&3&2&9\\
131&2&107&(1,11,0,11,7,6)&8&5&6&0&0&7&1\\
157&5&130&(0,11,6,1,0,4)&0&6&12&12&8&9&5
\end{array}
\]
The first row proves that every $u_d$ is non-zero. Frobenius at the $12$ primes of $K$ above each $q$ gives $48$ images in $W$. We must show that their squares span $\Sym^2 W$. Suppose a quadratic form vanishes on all of them. 

At each $q$ its monomial indexed by $(d,d')$ takes the value $a^{d+d'-2}v_dv_{d'}$. Independence of the characters of $\Fb_{13}^\times$ separates the terms by $d+d'\bmod12$.

For each odd residue there is only one monomial, and its value in the first row is non-zero. For each even residue we have a linear system with columns $v_dv_{d'}$ and one row per prime $q$. For instance, residue $6$ gives the three columns $v_0v_6,v_2v_4,v_8v_{10}$. For a system with $m$ columns the last entry below is the determinant modulo $13$ on the first $m$ rows.
\[
\renewcommand{\arraystretch}{0.90}
\setlength{\arraycolsep}{5pt}
\begin{array}{c|l|r}
d+d'\bmod12&(d,d')&\det\\ \hline
0&(0,0),(2,10),(4,8),(6,6)&2\\
2&(0,2),(1,1),(4,10),(6,8)&1\\
4&(0,4),(2,2),(6,10),(8,8)&6\\
6&(0,6),(2,4),(8,10)&4\\
8&(0,8),(2,6),(4,4),(10,10)&7\\
10&(0,10),(2,8),(4,6)&4
\end{array}
\]
All six determinants are non-zero, so the quadratic form vanishes identically.

\subsection{Trace agreement and the isogeny}
For $h=f,k,g$, column $i$ records $C_h(i)$.
\[
\renewcommand{\arraystretch}{0.90}
\setlength{\arraycolsep}{4.6pt}
\begin{array}{r|c|*{13}{r}}
 q&h&0&1&2&3&4&5&6&7&8&9&10&11&12\\ \hline
53&f&4&8&2&0&4&4&2&4&2&6&8&0&6\\
  &k&3&5&2&4&3&3&3&5&3&9&6&1&4\\
  &g&2&7&3&1&3&5&2&2&2&2&5&8&8\\ \hline
79&f&10&6&8&2&6&4&8&10&0&10&6&4&2\\
  &k&8&8&5&3&7&2&5&7&5&11&7&6&3\\
  &g&4&10&9&9&6&3&7&4&1&6&4&3&10\\ \hline
131&f&6&4&10&10&12&6&6&22&14&8&14&8&8\\
  &k&9&4&11&9&13&9&5&14&13&10&12&13&7\\
  &g&17&6&12&15&5&13&10&7&8&5&10&6&14\\ \hline
157&f&18&18&10&10&6&6&12&10&16&6&12&12&18\\
  &k&13&19&7&10&11&12&10&9&15&11&8&13&17\\
  &g&8&23&6&11&16&11&13&9&10&5&10&14&18
\end{array}
\]

At the prime where $\zeta$ reduces to $z^a$, formula~\eqref{eq:trace} gives $T_h=-\sum_{i=0}^{12}C_h(i)\zeta^{ia^{-1}}$, with $a^{-1}$ taken modulo $13$.

Put $s_1=\ell(13)$ and $s_2=\ell(52)$. Dividing by $13$ or $52$ shifts the logarithm by $-s_1$ or $-s_2$. The four pairs $(s_1,s_2)$ are $(11,0)$, $(8,3)$, $(5,7)$ and $(0,9)$, respectively.

Reading the columns modulo $13$ gives
\[
 C_g(i)=C_k(i+s_1)+C_f(i+s_2)-C_k(i+s_2).
\]
For instance, $q=53$ and $i=0$ give $2=1+4-3$. Thus at all $48$ primes
\[
 T_g=T_{k/13}+T_{f/52}-T_{k/52}=T_D
\]
where $T_D$ is the trace on $D$ by the sign decomposition. The same equality holds for the inverse character. Since no row for $g$ is constant and the minimal polynomial of $\zeta$ is $1+X+\cdots+X^{12}$, these traces are non-zero. The determinants agree by~\eqref{eq:dual}.

\begin{proof}[Proof of Proposition~\ref{prop:match}]
Both representations are trivial modulo $\pi$, the one on $D$ is diagonal, and the squares of the $48$ Frobenius vectors span $\Sym^2 W$. Lemma~\ref{lem:compare} now gives equality of the characteristic polynomials on $G$. Faltings' theorem \cite{Faltings} gives semisimplicity over $\Qb_{13}$, hence over $K_\pi$. Indeed, for a $G$-stable $K_\pi$-subspace, averaging a $G$-equivariant $\Qb_{13}$-linear projection onto it over the powers of $\delta$ makes the projection $K_\pi$-linear. Brauer--Nesbitt gives an isomorphism over $K_\pi$.

Let $V$ be the $\Qb$-space of quasi-homomorphisms from $A_{13,g}$ to $D$ defined over $K$ and commuting with $\delta$. By Faltings' homomorphism theorem the isomorphism lies in $V\otimes_\Qb\Qb_{13}$, since commutation with $\delta$ is a linear condition. Invertibility on rational Tate modules is open, so some element of the dense subspace $V$ is invertible there. Clearing denominators gives the isogeny.
\end{proof}

\medskip

\section{The rank upper bound via a Hermitian curve}\label{sec:upper}

Take the prime $p=3119$ and $q=p^2$. Since $p+1=4\cdot780$, we have $2e\mid p+1$ for every $e\mid780$. Write $A(m)=[x^{p-1}]g(x)^m\in\Fb_p$ for the coefficient of $x^{p-1}$ after reduction.

The Hermitian curve over $\Fb_q$ is the smooth plane curve $U^{p+1}+V^{p+1}=W^{p+1}$. It dominates the reductions of all the $C_{e,f}$ under consideration. An equivariant isogeny forces the primitive Frobenius traces on $C_{e,g}$ to be divisible by $p$ in the ring of algebraic integers. These are the traces on the $\zeta_e^i$-eigenspaces of the deck action on $H^1_{\et}$ with $\gcd(i,e)=1$. For mixed $i$, the trace reduces to a product of two coefficients.

\begin{lem}\label{lem:odd}
Let $e\mid780$ and let $i$ be mixed for $e$. Put $k=(p+1)i/e-1$ and $b=p-1-k$. If $H_e\ne0$, then
\begin{equation}\label{eq:odd}
 A(k)A(b)=0.
\end{equation}
\end{lem}

\begin{proof}
Work over the unramified quadratic extension $L/\Qb_p$ with ring of integers $\cO_L$ and residue field $\Fb_q$, fixing embeddings of $\qb$ into $\overline{\Qb}_p$ and $\Qlb$ for a prime $\ell\ne p$. For $h=f,g$ the normalization of $\Pb^1_{\cO_L}$ in $L(C_{e,h})$ is smooth. Indeed $p\nmid e$ and the discriminants of $f,g$ are $4,1/169$, so the affine models are smooth. Near infinity put $t=1/x$, extract an $e$th root of the unit $t^3h(1/t)$ \'etale locally and divide it by $w$ to obtain $y^e=t^3$. For $d=\gcd(e,3)$ the normalization has $d$ smooth branches $t=u^{e/d}$, $y=\xi u^{3/d}$ with $\xi$ representing $\mu_e/\mu_{e/d}$. The deck transformation permutes them cyclically.

Use geometric $H^1_{\et}$ with coefficients in $\Qlb$. Let $F$ be the $q$-power endomorphism of each special fibre over $\Fb_q$, so $F^*$ acts as geometric Frobenius~\cite[(1.15.1)]{DeligneWeilI}.

In the affine chart $W=1$, the map to the reduction of $C_{e,f}$ is
\[
 x=U^{(p+1)/2},\qquad w=\epsilon U^{(p+1)/(2e)}V^{(p+1)/e},\qquad \epsilon\in\Fb_q^\times,\quad \operatorname{ord}(\epsilon)=2e.
\]
Indeed $w^e=-x(1-x^2)$. The Hermitian curve has genus $p(p-1)/2$. Counting norm fibres and adding the $p+1$ points at infinity gives $(p-2)(p+1)^2+3(p+1)=p^3+1$ points. This attains the Weil upper bound, so every eigenvalue of $F^*$ is $-p$~\cite[(1.5.1) and Thm.~1.6]{DeligneWeilI}. The same holds on $H^1_{\et}$ of $C_{e,f}$ since pullback is injective by the degree formula~\cite[\S24, p.~145, (f)]{MilneLEC}.

Suppose $H_e\ne0$. By Lemma~\ref{lem:match} we have an equivariant isogeny over $\qb$. Choose a finite extension of $L$ over which it is defined and let $r$ be the relative residue degree. Via Abel--Jacobi pullback~\cite[Cor.~9.6]{MilneJV} the isogeny identifies the primitive parts of $H^1_{\et}$ of the generic fibres as Galois representations over that extension. Smooth proper base change (SGA~4, Exp.~XVI, Cor.~2.2) commutes with the deck projectors, so $(F^*)^r$ has the same eigenvalues on both primitive parts after reduction. Thus each eigenvalue $\alpha$ on the primitive part for $g$ satisfies $\alpha^r=(-p)^r$. In particular $\alpha/p$ is a root of unity.

Let $\chi\colon\Fb_q^\times\to\mu_e(\qb)$ lift $a\mapsto a^{(q-1)/e}$ at the chosen prime over $p$, and set $\chi(0)=0$. Since $e\mid q-1$, $F^*$ commutes with $\delta^*$. On the $\zeta_e^i$-eigenspace of $\delta^*$ for $C_{e,g}$ the trace of $F^*$ is $T_i=-\sum_{x\in\Fb_q}\chi(g(x))^i$.
Indeed, as in~\eqref{eq:trace}, compare the coefficients of $j\mapsto\zeta_e^{ij}$ in the Lefschetz formula for $\delta^j F$~\cite[Thm.~25.1]{MilneLEC}. The cohomological side is $1+q-\tr((\delta^j F)^*\mid H^1_{\et})$. The fixed points of $\delta^j F$ are simple because the differential of $\delta^j F$ is zero. For $x\in\Fb_q$ with $g(x)\ne0$ the fixed point count is $\sum_{a=0}^{e-1}(\zeta_e^j\chi(g(x)))^a$. The zeros contribute independently of $j$, and the contribution at infinity has period dividing $d$. Mixedness excludes $e=1,3$, so $d<e$ and there is no primitive contribution at infinity.

As $T_i/p$ is an algebraic integer, reduction at our prime gives, for $n=(q-1)i/e$,
\[
 0=-\sum_{x\in\Fb_q}g(x)^n=[x^{q-1}]g(x)^n.
\]
Here $q-1<3n<2(q-1)$ by mixedness, so only degree $q-1$ survives the power sum. Now $n=pk+b$ and $g(x)^n=g(x^p)^k g(x)^b$ in characteristic $p$. For $m=k,b$, mixedness gives $p-2<3m<2p-1$, hence $p-1\le3m<2(p-1)$ since $3\mid p+1$.

All exponents in $g(x^p)^k$ are multiples of $p$, so a term of $g(x)^b$ contributing to degree $q-1$ must have degree congruent to $-1$ modulo $p$. The degree bound forces that degree to be $p-1$, leaving degree $p(p-1)$ in $g(x^p)^k$. Thus $[x^{q-1}]g(x)^n=A(k)A(b)$, proving~\eqref{eq:odd}.
\end{proof}

\begin{proof}[Proof of Theorem~\ref{thm:rank64}]
For each divisor $e>1$ of $780$ other than $3,4,6,10,13$, the table gives the least mixed index $i$ and $B=A(k)A(b)\bmod p$. By the same degree bounds and $-5/13\equiv1919\pmod p$, each factor is computed by $A(m)=-\sum_{a\in\Fb_p}(a^3-a+1919)^m$.
\[
\renewcommand{\arraystretch}{0.90}
\begin{array}{rrr@{\qquad}rrr@{\qquad}rrr}
 e&i&B&e&i&B&e&i&B\\ \hline
 2&1&2304&30&11&2865&130&47&2316\\
 5&2&382&39&14&220&156&53&680\\
 12&5&2823&52&19&2837&195&67&1451\\
 15&7&1891&60&23&1537&260&87&2926\\
 20&7&2271&65&22&1416&390&131&2585\\
 26&9&2487&78&29&1442&780&263&1724
\end{array}
\]
For instance, $e=12$ gives $k=1299$, $b=1819$ and $204\cdot1344\equiv2823\pmod p$. Every entry $B$ is non-zero, so Lemma~\ref{lem:odd} gives $H_e=0$ for all listed orders. By~\eqref{eq:rank}, \eqref{eq:forty} and Proposition~\ref{prop:match}, we obtain $r_{60}=40$ and $r_{780}=40+24=64$.
\end{proof}

\begin{rmk}\label{rmk:rank-context}
The semistable cyclic bound $56$ is attained at Faltings height $210$ by $y^2=x^3+x+z^{1260}$~\cite[Thm.~4.2]{Stiller_Picard}. Its singular fibres are all of type $\I_1$, and the weighted Wronskian of \S\ref{subsec:ramification} gives the stack-theoretic ramification divisor $1259[0]+839[\infty]$ on its base. Shioda's isotrivial example $y^2=x^3+1+z^{360}$ has rank $68$ at Faltings height $60$, with $j=0$ and all singular fibres of type $\mathrm{II}$~\cite[pp.~109--110]{Shioda92}. See~\cite{Shioda86,Heijne} for the Delsarte method and rank computations.

Whether Mordell--Weil ranks of Jacobian elliptic surfaces of positive height over $\Pb^1_{\Cb}$ are unbounded as the Faltings height grows remains open~\cite[Question~14.3]{SS}. For every odd prime $p$, Tate and Shafarevich constructed isotrivial elliptic curves of arbitrarily large Mordell--Weil rank over $\Fb_p(t)$~\cite[Thm.~2]{TS67}. Ulmer's examples show that the Mordell--Weil ranks of non-isotrivial elliptic curves over $\Fb_q(t)$ are unbounded for every fixed finite field $\Fb_q$~\cite[Thm.~1.5]{Ulmer}.
\end{rmk}

    \medskip

    \section*{Acknowledgements}
    Generative AI tools were used in the preparation of this manuscript. In particular, they assisted in organizing the explicit Frobenius computations in Section~\ref{sec:match} and working out the Hermitian curve reduction in Section~\ref{sec:upper}, as well as in checking proofs, refining the exposition, and verifying references. The author independently verified all mathematical arguments and computations and takes full responsibility for the content of the paper.

    \medskip

    \bibliographystyle{alpha}
    \bibliography{main.bib}

    \vspace{+19pt}

    \noindent Jun-Yong Park \enspace -- \enspace \texttt{june.park@sydney.edu.au} \\
    \textsc{School of Mathematics and Statistics, University of Sydney, Australia}

\end{document}